\documentclass{amsart}

\usepackage{amsmath}

\allowdisplaybreaks
\usepackage{setspace}
\usepackage{hyperref}
\usepackage{cleveref}
\usepackage[utf8]{inputenc}
\usepackage{pst-node} 
\usepackage[english]{babel}
\usepackage{amsfonts}
\usepackage{amsthm}
\usepackage[all]{xy}
\usepackage{tikz-cd}
\usepackage{amssymb}
\usepackage{color}
\usepackage{xcolor}

\newcommand{\Aut}{{\rm Aut}}
\usepackage{xcolor}
\usepackage{graphicx} 

\usepackage{xfrac}
\usepackage{amssymb}
\usepackage{amsfonts, bm}
\usepackage{romanbar}

\newcommand{\du}{{\mathrm d\,}}
\newcommand{\Ad}{\mathrm{Ad\,}}
\newcommand{\Id}{\mathrm{Id}}
\newcommand{\Inn}{{\mathrm Inn}}

\newcommand{\GL}{\mathrm{GL}}
\newcommand{\SL}{\mathrm{SL}}

\newcommand{\SO}{\mathrm{SO}}
\newcommand{\Fix}{\mathrm{Fix}}

\let\ol=\overline
\let\ap=\alpha

\let\mi=\setminus

\newcommand{\N}{{\mathbb N}}
\newcommand{\mT}{{\mathbb T}}
\newcommand{\mS}{{\mathbb S}}
\newcommand{\Z}{{\mathbb Z}}
\newcommand{\R}{{\mathbb R}}

\newcommand{\Lc}{{\mathcal L}}
\newcommand{\G}{{\mathcal G}}

\newcommand{\Hm}{{\mathbb H}}
\newcommand{\D}{{\mathfrak D}}

\newcommand{\ad}{\mathrm{ad}\,}

\newcommand{\mcal}{\mathcal}

\newtheorem{thm}{Theorem}[section]
\newtheorem{cor}[thm]{Corollary}
\newtheorem{lem}[thm]{Lemma}
\newtheorem{prop}[thm]{Proposition}

\newtheorem{example}[thm]{Example}
\newtheorem{remark}[thm]{Remark}

\begin{document}

\title[Topological $R_\infty$-property]{Topological $R_\infty$-property for Lie groups 
and almost connected locally compact groups}
\author{Ravi Prakash}
\address{Ravi Prakash\\
Department of Mathematics\\
Ashoka University\\
Sonipat, Haryana 131029, India}
\email{raviprakashg0@gmail.com}
\author{Riddhi Shah}\
\address{Riddhi Shah\\
School of Physical Sciences\\
Jawaharlal Nehru University\\
New Delhi 110067, India}
\email{rshah@jnu.ac.in, riddhi.kausti@gmail.com}

\begin{abstract}
Topological $R_\infty$-property was introduced by the authors earlier and it was studied 
for connected solvable Lie groups and some non-solvable Lie groups. 
In this paper, we prove that all connected semisimple, more generally, non-solvable Lie groups 
have topological $R_\infty$-property. We show that a connected Lie group has this property if 
its simply connected covering group has the same property; but the converse does not hold in general. 
We obtain sufficient conditions for a compactly generated Lie group to have topological 
$R_\infty$-property and construct many new examples of such groups with this property. 
Furthermore, we prove that any almost connected locally compact group whose identity component is nontrivial has 
infinitely many conjugacy classes. We also show that any non-amenable almost connected locally compact 
group  has topological $R_\infty$-property. We calculate the Reidemeister number of the shift map and its powers 
to illustrate that many compact and locally compact groups do not have topological $R_\infty$-property. 
Some of these results extend earlier work by the authors. 
\end{abstract}

\maketitle


\tableofcontents
\section{Introduction}
Let $G$ be a group and $\varphi\in\Aut(G)$.
For $g, x\in G$, the $\varphi$-twisted conjugacy action of $G$ on itself is defined as $(g, x) \mapsto gx\varphi(g^{-1})$.
We denote the orbit of $x$ by $[x]_\varphi$ and it is called the $\varphi$-twisted conjugacy class of $x$ or Reidemeister class of $x$.
This action is the usual conjugacy action of $G$ on itself and orbits are the usual conjugacy classes if $\varphi=\Id$, the identity 
automorphism of $G$. The set of all orbits of this action is denoted by $\mcal{R}(\varphi) :=\{[x]_\varphi\mid x \in G\}$.
The cardinality of  $\mathcal{R}(\varphi)$, denoted by $R(\varphi)$, is called the Reidemeister number of $\varphi$. 
  A group $G$ is said to have $R_{\infty}$-property if $R(\varphi)=\infty$ for all $\varphi \in \Aut(G)$.
  
Twisted conjugacy originated in Nielsen-Reidemeister fixed point theory which is about determining the minimal number 
of fixed points in a homotopy class of a homeomorphism on a compact manifold (see e.g.\  \cite{F1, F2}). 
It also arises in other areas of Mathematics such as Representation theory, Dynamical Systems, Number theory, Algebraic geometry 
and Galois cohomology, see Fel'shtyn \cite{F1}, Fel'shtyn and Troitsky \cite{FT1}, Gon\c{c}alves 
et al \cite{GSaW}, Serre \cite{Se} and the references cited therein. Twisted conjugacy classes are also used in Physics; in particular in 
String theory, see Figueroa-O'Farrill and Stanciu \cite{FiSt}. To classify which classes of groups have the $R_{\infty}$-property 
is an active research area, which was initiated by Fel'shtyn and Hill \cite{FH}. We refer to \cite{FN, FT2} and 
the references cited therein for more details.

Twisted conjugacy classes for abelian groups were studied by Dekimpe and Gon\c{c}alves in \cite{DeG}, and for simply connected nilpotent Lie groups 
by Dekimpe and Pennincks \cite{DeP}. Recently, in \cite{PrSh}, the authors defined the notion of topological $R_\infty$-property for (Hausdorff) 
topological groups and studied  twisted conjugacy classes and this property in solvable Lie groups. 
They also constructed many examples of solvable and non-solvable Lie groups with this property in \cite{PrSh}.

A (Hausdorff) topological group $G$ is said to have topological $R_\infty$-property if $R(\varphi)=\infty$ for all $\varphi\in\Aut(G)$, where
$\Aut(G)$ is the group of automorphisms of $G$ which are homomorphisms as well as homeomorphisms.  Clearly, $R_\infty$-property implies 
topological $R_\infty$-property. If $G$ is any group without a topology, we assume that $G$ is endowed with the discrete topology, and 
any bijective map on $G$ is a homeomorphism, and in particular, any abstract automorphism of $G$ belongs to $\Aut(G)$. 
Thus if $G$ has discrete topology, then the topological $R_\infty$-property is the same as the $R_\infty$-property for $G$. 

In this paper, we study topological $R_\infty$-property for connected semisimple, more generally, non-solvable Lie groups and certain subclasses 
of almost connected locally compact groups. It has been proved that a connected non-solvable linear algebraic group over an algebraically closed 
field has algebraic $R_\infty$-property, i.e.\ all automorphisms of such groups which are (algebraic) morphisms have this property 
 \cite[Theorem 2]{BB1}. Recently, the authors studied twisted conjugacy classes in connected solvable Lie groups and they characterised automorphisms 
which have infinitely many twisted conjugacy classes \cite[Theorem 3.1]{PrSh}. They also obtained sufficient conditions on connected solvable non-nilpotent 
Lie groups to have topological $R_\infty$-property \cite[Theorem 5.1]{PrSh}, using which they showed that solvable non-abelian groups of 
upper-triangular real matrices and the Walnut group have this property \cite[Theorem 5.3 and Proposition 5.7]{PrSh}. As for semisimple (non-solvable) 
Lie groups, it was known that $\SL(n,\R)$ and $\GL(n,\R)$ have this property for $n\geq 3$ \cite[Theorem 1]{N1}, and it was proven for $n=2$ 
by the authors \cite[Theorem 5.8]{PrSh}, and many examples of non-solvable Lie groups were given with this property in \cite{PrSh}. 

This raises a question whether all connected semisimple (more generally, non-solvable) Lie groups have topological $R_\infty$-property. 
We prove that the answer is indeed affirmative in the following.

\medskip
\noindent{\bf \Cref{Non-solv}.}
\emph{Any connected non-solvable Lie group has topological $R_\infty$-property. 
In particular, this holds for any connected semisimple Lie group.}

\medskip
Using \Cref{Non-solv} and \cite[Theorem 3.1]{PrSh}, we get the following: 

\medskip
\noindent{\bf \Cref{covering}.}
\emph{Let $G$ be a connected Lie group and $\tilde G$ be the universal covering group of $G$. Let $\ap\in\Aut(G)$ 
and $\tilde\ap\in\Aut(\tilde G)$ be the lift of $\ap$. Then $R(\ap)=\infty$  if and only if $R(\tilde\ap)=\infty$. If $\tilde G$ 
has topological $R_\infty$-property, then so does $G$.}

We construct a counter example to show that the converse of \Cref{covering} does not hold. In particular, we show that the universal covering group 
of the Walnut group does not have topological $R_\infty$-property (more generally, see \Cref{non-ex}).

\medskip
A locally compact group $G$ is said to be almost connected if $G/G^0$ is compact, where $G^0$ is the (identity component) connected component 
of the identity in it. Note that Theorem \ref{Non-solv} does not extend to the class of almost connected locally compact non-solvable  groups 
(see Corollary \ref{cpt-cor} and Remark \ref{cpt-rem} which are consequences of the following).

\medskip
\noindent{\bf \Cref{shift}.}
\emph{Let $H$ be an arbitrary nontrivial group. Let $G=\prod_{n\in\Z}H_n$, where $H_n=H$ for all $n\in\Z$. Then for the shift map $\sigma$, 
$R(\sigma^k)=1$ for all $k\in\Z$. In particular, $G$ does not have $R_\infty$-property.}

\medskip
It was shown earlier by the authors that any nontrivial connected Lie group has infinitely many conjugacy classes \cite[Theorem 4.1]{PrSh}. We extend this 
to all non-compact almost connected locally compact groups.  Also, as we know that the second part of Theorem 4.1 of \cite{PrSh} does not hold for compact 
groups as shown in \Cref{shift} since no power of the shift map has infinitely many twisted conjugacy classes. The following theorem extends 
Theorem 4.1 of \cite{PrSh} to a certain subclass of almost connected locally compact 
groups. In particular, it shows that a nontrivial connected locally compact group has infinitely many conjugacy classes. 

\medskip
\noindent{\bf Theorem \ref{Conjloc}.}
\emph{Let $G$ be an almost connected locally compact group. Then the following hold:
\begin{enumerate} 
\item If $G^0$ is nontrivial, then $G$ has infinitely many conjugacy classes. 
\item If $G$ is not a compact extension of a closed connected normal nilpotent subgroup,  then there exists 
a subgroup $L$ of finite index in $\Aut(G)$, such that $R(\alpha)=\infty$ for every $\alpha\in L$; in particular, 
there exists  $n \in \N$ such that $R(\varphi^n) = \infty$ for every $\varphi\in\Aut(G)$. 
\end{enumerate}}

\medskip
In \Cref{shift}, we can choose $H$ to be compact connected and non-solvable, then $G$ is also compact connected 
and non-solvable, and it illustrates that \Cref{Non-solv} does not extend to all compact connected groups. 

The following theorem extends \Cref{Non-solv} to a certain subclass of almost connected locally compact groups. 
Note that such a group is non-amenable if and only if it is not a compact extension of a closed solvable normal subgroup. 

\medskip

\noindent{\bf \Cref{non-ame}.}
\emph{Any almost connected locally compact non-amenable group has topological $R_\infty$-property.}

\medskip

\noindent{\bf Notations:} For a (Hausdorff) locally compact group $G$, let $G^0$ denote the (identity component) connected component of the 
identity $e$ in $G$, it is a closed characteristic (normal) subgroup of $G$. $G$ is said to be almost connected if $G/G^0$ is compact. If $G$ is almost 
connected, it is Lie projective, i.e.\ it has compact normal subgroups $K_\alpha$, such that $\cap_\alpha K_\alpha=\{e\}$ and 
$G=\varprojlim_\alpha G/K_\alpha$, where $G/K_\alpha$ are Lie groups with finitely many connected components. Such a $G$ admits a largest
compact normal subgroup (say) $K$ such that $G/K$ is a Lie group with finitely many connected components; note that $K$ is 
characteristic in $G$. Every connected locally compact group $G$ has a largest closed normal solvable (resp.\ nilpotent) subgroup which is 
called the radical (resp.\ nilradical) of $G$; these are characteristic subgroups of $G$. 
A locally compact group $G$ is said to be amenable if it admits a left invariant mean on $L^\infty(G)$ (see e.g.\  \cite{Pi} for more details). 
All solvable groups and compact groups are amenable. Moreover a compact extension of an amenable group is amenable. 
If $C$ is a compact normal subgroup in $G$, then $G$ is amenable if and only if $G/C$ is so. An almost connected locally compact 
group is amenable if and only if $G/R$ is compact where $R$ is the radical of $G$.

Let $\Aut(G)$ denote the group of automorphisms (homomorphisms and homeomorphisms) of $G$ which is endowed 
with the compact-open topology. For $g\in G$, let $i_g$ denote the inner automorphism of $G$ by $g$, i.e. $i_g(x)=gxg^{-1}$, $x\in G$. 
The group $G$ is said to be compactly generated if it has a compact subset which generates the group $G$. 

A locally compact group $G$ is said to be a Lie group if $G^0$ is a Lie group and $G/G^0$ is discrete. Equivalently, it is a Lie group
 if and only if it has a neighbourhood of the identity $e$ which does not contain any nontrivial compact subgroups. 
 Let $G$ be a connected Lie group with the Lie algebra $\G$. The exponential map $\exp: \G\to G$ is a diffieomorphism in a 
 small neighbourhood of $0$ in $\G$. For $\varphi\in\Aut(G)$, there exists a  Lie algebra automorphism $\du\varphi$ of $\G$ such that 
 $\exp\,\circ\,\du\varphi=\varphi\,\circ\,\exp$. The map 
$\du:\Aut(G)\to\Aut(\G)$ is a continuous injective homomorphism whose image is closed in $\GL(\G)$. Thus $\Aut(G)$ 
can be realised as a subgroup of $\Aut(\G)$, the group of Lie algebra automorphisms of $\G$. For $g\in G$, $\Ad(g)=\du i_g$ 
defines the adjoint representation of $G$. If $G$ is semisimple, $\Ad(G)$ is a closed (linear) subgroup of $\GL(\G)$ and it is 
isomorphic to $G/Z$, where $Z$ is the center of $G$. A Lie group $G$ is compactly generated if and only if $G/G^0$ is finitely generated. 

In \S 2, we recall some useful results. We obtain sufficient conditions for compactly generated Lie groups to have topological $R_\infty$-property 
in \Cref{inf-solv} and construct many new examples of such groups with this property.  In \S 3, we prove topological $R_\infty$-property for connected 
non-solvable Lie groups in \Cref{Non-solv}, and prove \Cref{covering}. In \S 4, we first show that the Reidemeister number of the shift map is $1$ 
in \Cref{shift}. We discuss (twisted) conjugacy classes and topological $R_\infty$-property for almost connected locally compact groups and prove 
\Cref{Conjloc}, and also prove \Cref{non-ame} for non-amenable groups.

\section{Preliminaries}
In this section we recall some elementary known results which will be useful. We also obtain sufficient conditions for a compactly generated 
Lie groups to have topological $R_\infty$-property in \Cref{inf-solv} and construct many examples of such groups with this property. 
For a group $G$ with the identity $e$, let $\Fix(\varphi)$ denote the set of fixed points of $\varphi\in\Aut(G)$.
Let $\Id$ denote the identity map on $G$. Let $i_g$ denote the inner automorphism of $G$ by $g\in G$.
For any set $A$, let $|A|$ denote the cardinality of $A$. The following lemma is well-known. 

\begin{lem} \label{endo} 
Let $G$ be a group and $\varphi \in\Aut(G)$. Let $H$ be a $\varphi$-invariant normal subgroup of $G$.
Let  $\bar{\varphi}$ be the automorphism of $G /H$ induced by $\varphi$. Then the following hold:
$R(\bar{\varphi}) \leq R(\varphi)$. In particular, if $R(\bar{\varphi})=\infty$, then $R(\varphi)=\infty$.  
 If $H$ is characteristic in $G$ and $G /H$ has the $R_{\infty}$-property, then so does $G$.
\end{lem}

We recall some elementary lemmas which will be useful. 

\begin{lem}{\rm\cite[Corollary 4.2]{FT1}} \label{inner} Let $G$ be a group and $\varphi \in\Aut(G)$. For every $g\in G$, 
$R(i_g \circ \varphi)=R(\varphi \circ i_g)=R(\varphi)$. In particular, $R(i_g)=R(\Id)$, $g\in G$.
\end{lem}

 \begin{lem}\rm\cite[Lemma 2.3]{PrSh}{\label{inv}} Let $G$ be a group and $\varphi \in \Aut(G)$. 
 Let $H$ be a normal $\varphi$-invariant subgroup of $G$.  Let $\varphi'= \varphi|_H$ and $\bar \varphi$ 
 be the automorphism of $G/H$ induced by $\varphi$. 
 Then the following hold:
 \begin{enumerate}
\item[{$(1)$}] If $R(\varphi')=\infty$ and $|\Fix(\bar\varphi)|<\infty$, then $R(\varphi) = \infty$. 
\item[{$(2)$}] If $R(\varphi')=1$, then $|\Fix(\bar\varphi)|\le |\Fix(\varphi)|$. 
\item[{$(3)$}] If $R(\bar\varphi)=1$, then $R(\varphi)\leq R(\varphi')$. In particular, if $R(\varphi')=R(\bar\varphi)=1$, then \hfill\break $R(\varphi)=1$.
\item[{$(4)$}] If $H$ is finite, then $R(\varphi)<\infty$ if and only if $R(\bar\varphi)<\infty$.
\item[{$(5)$}] If $H$ is central in $G$, $R(\varphi')<\infty$ and $R(\bar\varphi)<\infty$, then $R(\varphi)<\infty$. 
\end{enumerate}
\end{lem}

In the following proposition, the statement (1) may be known, and the statement (2) provides a useful sufficient condition 
for a compactly generated Lie group to have topological $R_\infty$-property. If $G/G^0$ has topological $R_\infty$-property, 
then so does $G$ (cf.\ \Cref{endo}); e.g.\   for $n\geq 2$, $\SL(n,\Z)\ltimes\R^n$ and $\SL(n,\Z)\ltimes\mT^n$ have this property, 
as $\SL(n,\Z)$ has this property by Theorem 1.1\,(ii) of \cite{MuSa}.  Now the question arises that if $G/G^0$ does not have 
topological $R_\infty$--property but $G^0$ has this property, does it imply that $G$ also has it? The answer 
is yes if $G$ is a Lie group with finitely many connected components (cf.\ \Cref{inv}\,(1)).  The statement (2) below 
extends this to a larger class of Lie groups. For a solvable group $H$, let $l(H)$ denote the length of the derived series of $H$.

\begin{prop} \label{inf-solv} Let $G$ be an infinite group. Then the following hold:
\begin{enumerate}
\item If $G$ is solvable, then it has infinitely many conjugacy classes.
\item If $G$ is a compactly generated Lie group such that $G/G^0$ is solvable-by-finite. Then for $\varphi\in\Aut(G)$, 
$R(\varphi)=\infty$ if $R(\varphi|_{G^0})=\infty$. In particular, if $G^0$ has topological $R_\infty$-property, 
then so does $G$. 
\end{enumerate}
\end{prop}

\begin{proof} 
$(1):$ Suppose $G$ is an infinite solvable group and let $\Id$ denote the identity map on $G$. We need to show that 
$R(\Id)=\infty$. We prove this by induction on $l(G)$, the length of the derived series of $G$. 
If $l(G)=1$, then $G$ is an infinite abelian group, hence $R(\Id)=|G|=\infty$. Now suppose that the statement is true 
for all groups with $l(G)=n$ for some $n\in\N$. Now suppose $G$ is a solvable group with $l(G)=n+1$. 
Then $G/[G,G]$ is nontrivial and abelian, i.e.\ $l(G/[G,G])=1$. If $G/[G,G]$ is infinite, then $R(\ol\Id)=\infty$, 
where $\ol\Id$ is the identity automorphism of $G/[G,G]$. Thus $R(\Id)=\infty$ by \Cref{endo}. Now 
suppose $G/[G,G]$ is finite. Then $[G,G]$ is infinite, since $G$ is so. As $l([G,G])=n$, by induction 
$R(\Id|_{[G,G]})=\infty$. Now by Lemma \ref{inv}\,(1) (see \cite[Lemma 2.3\,(1)]{PrSh}) we have that 
$R(\Id)=\infty$. 

\smallskip
\noindent $(2):$ Now suppose $G$ is a compactly generated Lie group such that $G/G^0$ is solvable-by-finite i.e.\ $G/G^0$ has a subgroup of finite index 
which is solvable.  Then $G^0$ is a closed normal characteristic subgroup of $G$. Let $\varphi\in\Aut(G)$. Let $\varphi'=\varphi|_{G^0}$ and let 
$\bar\varphi$ be the automorphism of $G/G^0$ induced by $\varphi$.  As $G$ is compactly generated, $G/G^0$ is a discrete finitely generated Lie group 
which is solvable-by-finite.  Then there exists a normal subgroup of finite index in $G/G^0$ which is $\varphi$-invariant and solvable. 
Thus $G$ has a normal $\varphi$-invariant subgroup of finite index (say) $H$ such that $H/G^0$ is solvable. Moreover $H/G^0$ is finitely generated; 
equivalently, $H$ is compactly generated. By Lemma \ref{inv}\,(1) $R(\varphi)=\infty$ if $R(\varphi|_H)=\infty$. Therefore, 
we may replace $G$ by $H$ and assume that $G/G^0$ is solvable. 

If $R(\bar\varphi)=\infty$, then by \Cref{endo}, $R(\varphi)=\infty$. Now suppose $R(\bar\varphi)<\infty$. 
As $G/G^0$ is finitely generated and solvable, $|\Fix(\bar\varphi)|<\infty$ \cite[Corollary 3.6]{PrSh}. As in the hypothesis, we have that 
$R(\varphi')=\infty$. Then by \Cref{inv} (see \cite[Lemma 2.3]{PrSh}), $R(\varphi)=\infty$. The second assertion follows from the first.
\end{proof}

The statement (1) in \Cref{inf-solv} is not known for a general non-solvable group even if it is compact, except when it is a connected Lie group. 
Statement (2) in \Cref{inf-solv} helps us find new examples of solvable Lie groups (with not necessarily finitely many connected components)  
which have topological $R_\infty$-property. 

\begin{example} \label{ex-solv0}
Let $G=H\ltimes L$, where $L$ is one of the following Lie groups: $\R\ltimes\R$, the Walnut group or the group of $n\times n$ upper triangular real 
matrices with positive entries on the diagonal for any $n\geq 2$, and $H$ is any discrete finitely generated solvable Lie subgroup of $\Aut(L)$  
(in fact, any closed solvable subgroup of $\Aut(L)$ is compactly generated \cite[Main Theorem]{HN}, as $\Aut(L)$ is a closed subgroup of $\GL(\Lc)$, 
where $\Lc$ is the Lie algebra of $L$). E.g.\ $H$ can be any discrete cyclic subgroup of $\Aut(L)$ or a lattice in the radical of $\Aut(L)^0$. 
 Then as $G^0=L$ has topological $R_\infty$-property in either case \cite[Corollary 5.2, Theorem 5.3 and Proposition 5.7]{PrSh}, we get by 
 \Cref{inf-solv} that $G$ also has topological $R_\infty$-property. One can take $L$ to be any connected Lie group with topological $R_\infty$-property. 
 \end{example}

Using \Cref{inf-solv} and Theorem 5.1 of \cite{PrSh}, we can construct more examples of solvable Lie groups with topological 
$R_\infty$-property as given below. 

\begin{example} \label{ex-solv} Let $G=M\times L$, where $L$ is the group of $n\times n$ upper triangular real matrices for some $n\geq 2$ and 
$M$ is a compactly generated locally compact solvable Lie group such that $l(M^0)<l(L^0)=n$. Then $G$ has topological $R_\infty$-property. 
By \Cref{inf-solv}, it is enough to show this for $G$ when it is connected, that is, we may assume that $G=G^0=H^0\times L^0$. Let $G_n$ and $L_n$ 
be the $n$th subgroup in the derived series in $G$ and $L$ respectively.  As $l(H^0)<l(L^0)=n$, we get that $G_n=L_n$, which is a one-dimensional 
vector subgroup that is characteristic in $G$ and it is not central in $L$, and hence it is not central in $G$. Now $G$ has topological 
$R_\infty$-property by \cite[Theorem 5.1\,(2)]{PrSh}. 

One can also take $G$ to be a finite product of 
compactly generated solvable Lie groups in which there is a unique subgroup whose derived series has the maximum length and its connected 
component of the identity is $L$, then $G$ has topological $R_\infty$-property. It does not matter if the other groups in the product have this property 
or not.  E.g.\ $G=U_n\times L$ or $G=\Z^k\times\mT^l\times \R^m\times L$, where $U_n$ is the group of $n\times n$ strictly upper triangular real 
matrices, $n\geq 2$, $\mT^l=(\mS^1)^l$, $L$ is as above and $k,l,m\geq 0$. Here, $l(U_n)=n-1<l(L)$. These groups have topological $R_\infty$-property 
but neither $U_n$ nor (nontrivial) groups of the form $\Z^k\times \mT^l\times\R^m$ have this property. 
\end{example}

There are many solvable Lie groups for which we do not know if they have topological $R_\infty$-property. For e.g.\ $G=L\times L$ where 
$L$ is any of the groups in \Cref{ex-solv0}.

\begin{remark} We may note here that the condition in \Cref{inf-solv}\,(2) is sufficient but not necessary: In Example 3.8 of \cite{PrSh}, 
for $G=\Z\ltimes\R$, where the $\Z$-action on $\R$ is given by $(z,0)(0,r)(-z, 0)=(0,\beta^zr)$, $z\in\Z$, $r\in\R$, $\beta\in\R^*\mi\{\pm 1\}$, 
it is shown that $G$ has topological $R_\infty$-property, even though $G^0=\R$ does not have this property and $\Z$ is a cyclic group 
(which also does not have this property). 
\end{remark}

As for nilpotent Lie groups, we know that $\R^n$, $\mT^l=(\mS^1)^l$ and the groups $U_n$ as above do not have (topological) 
$R_\infty$-property \cite{N2}. However there are examples of nilpotent Lie groups which have topological $R_\infty$-property.

\begin{example} \label{nilptop}
We show that the following examples of simply connected nilpotent Lie groups corresponding to the specific 
Lie algebras constructed in \cite{Dy} and \cite{D1} respectively have topological $R_\infty$-property. 
\begin{enumerate}
\item Let $\mcal{L}$ be the free nilpotent 
Lie algebra of rank $2$ and class $6$ as given on page no.\ 53 of \cite{Dy}. Consider the ideal $\mcal{J}$ of $\mcal{L}$ 
as given on page no.\ 54 of \cite{Dy}. Then $\mcal{L}/\mcal{J}$ is a $9$-dimensional Lie algebra and every automorphism 
of $\mcal{L}/\mcal{J}$ is unipotent (see page no.\ 55 of \cite{Dy}). Let $M$ be the simply connected nilpotent Lie group 
with the Lie algebra $\mcal{L}/\mcal{J}$. Then for every $\phi\in\Aut(M)$, $\du\phi$ is unipotent and $1$ is an eigenvalue 
of $\du\phi$. So by Theorem 3.1 of \cite{PrSh} we have that $M$ has topological $R_\infty$-property. 

\item Consider the example of a $3$-step nilpotent Lie algebra $\mcal{N}$ from \cite{D1} which is given 
before Corollary 4.4 of \cite{D1}.  Let $N$ be the simply connected nilpotent Lie group with the Lie algebra $\mcal{N}$. 
As shown in Corollary 4.4 of \cite{D1}, $\Aut(N)$ consists of unipotent elements, i.e.\ for each $\phi\in\Aut(N)$, $\du\phi$ is 
unipotent as an element of $\GL(\mcal{N})$, and hence $1$ is an eigenvalue of $\du\phi$. 
Then by Theorem 3.1 of \cite{PrSh} we have that $N$ has topological $R_\infty$-property.
\end{enumerate}
\end{example}

\section{Topological $R_\infty$-property for non-solvable Lie groups} \label{sect2}

In this section we prove topological $R_\infty$-property for any connected semisimple, more generally, for any non-solvable 
Lie group. There are many examples of connected solvable Lie groups without this property, and earlier, the authors 
obtained sufficient conditions on a connected solvable (non-nilpotent) Lie group to have topological $R_\infty$-property 
\cite[Theorem 5.1]{PrSh}, which helped in proving this property for some types of connected solvable Lie groups. 
There have been some results on this property for some semisimple Lie groups, for e.g.\ $\SL(n, \R)$ and 
$\GL(n, \R)$, $n \geq 2$ have topological $R_\infty$-property (\cite[Theorem 1]{N1}, and  \cite[Theorem 5.8]{PrSh}) and the authors 
also proved earlier that certain non-solvable Lie groups have this property \cite[Corollary 5.9]{PrSh}. It has been proved that 
a connected non-solvable linear algebraic group over an algebraically closed field satisfies algebraic $R_\infty$-property, which is for 
morphisms on algebraic groups \cite[Theorem 2]{BB1}. We consider all continuous automorphisms of a connected non-solvable  
(real) Lie group and show that they have infinitely many twisted conjugacy classes. 

We first recall the following lemma by Mitra and Sankaran  \cite{MiSa} which holds for finite order automorphisms of a group.
The lemma will be used in proving \Cref{Non-solv}.

\begin{lem} {\rm\cite[Lemma 2.4]{MiSa}} \label{finord}
Let $G$ be a group and $\phi\in\Aut(G)$. Suppose $g,h\in\Fix(\phi)$ be such that $[g]_\phi=[h]_\phi$.
Suppose $\phi^n=\Id$. Then $g^n$ and $h^n$ are conjugate in $G$.
\end{lem}

We now recall the following theorem by Borel and Mostow \cite{BoMo} on non-solvable Lie algebras which will be very useful. 
A Lie algebra automorphism of a Lie algebra $\G$ is said to be semisimple if it is semisimple as an element of $\GL(\G)$. 
Recall that for $X\in\G$,  $\ad X:\G\to\G$ is defined as $\ad X(Y)=[X,Y]$, where $[\cdot ,\cdot]$ denotes the Lie bracket 
operation in the Lie algebra $\G$. We will not define regular elements as we are mainly interested in the existence of 
a certain type of a one-parameter subgroup in the set of fixed points of a semisimple automorphism of a non-solvable Lie group. 

\begin{thm}{\rm\cite[Theorem 4.5]{BoMo}} \label{BM}
A semisimple automorphism $\psi$ of a non-solvable Lie algebra $\G$ leaves fixed an element $Y$ such that 
$\ad Y$ is not nilpotent, and which is regular when $\G$ is semisimple. 
\end{thm}

A one-parameter subgroup $\{x_t\mid t\in\R\}$ in a connected Lie group $G$ is the image of a continuous homomorphism from 
$\R\to G$ given by the map $t\mapsto x_t$, $t\in\R$. Any one-parameter subgroup is the image under the exponential map of a 
one-dimensional subspace of the Lie algebra $\G$ of $G$. Recall that $\{x_t\mid t\in\R\}$ is said to be unipotent if each $\Ad x_t$ 
is unipotent; equivalently, $\ad X$ is nilpotent, where $x_t=\exp(tX)$, $t\in\R$, for some $X\in \G$. For $\phi\in\Aut(G)$, if $\du\phi(X)=X$ 
for some $X\in\G$, then $\phi(\exp(tX))=\exp(tX)$, i.e.\ $\exp(tX)\in\Fix(\phi)$, $t\in\R$. Since any finite order automorphism
of $\G$ is semisimple, we get the following.

\begin{cor} \label{cor-BM} Let $G$ be a connected non-solvable Lie group and let $\phi\in\Aut(G)$ be a finite order automorphism. 
Then $\Fix(\phi)$ contains a nontrivial one-parameter subgroup which is not unipotent. 
\end{cor}

\begin{proof} Note that any nontrivial finite order automorphism $\phi$ of $G$ is semisimple, i.e.\ $\du \phi$ is semisimple. 
By \Cref{BM} (see \cite[Theorem 4.5]{BoMo}), we have that there exists a non-zero $X\in\G$ such that $\du\phi(X)=X$ 
and $\ad X$ is not nilpotent. Then $\exp(tX)=\exp(\du\phi(tX))=\phi(\exp(tX))$, $t\in\R$. Thus $\{\exp(tX)\mid t\in\R\}$ is 
a one-parameter subgroup contained in $\Fix(\phi)$. If possible, suppose $\{\exp(tX)\mid t\in\R\}$ is unipotent, i.e.\ all $\Ad x_t$ 
are unipotent elements. As $\Ad (\exp (tX))=\exp(t\, \ad X)$, $t\in\R$, we have that $\ad X$ is nilpotent. 
This leads to a contradiction. Thus $\{\exp(tX)\mid t\in\R\}$ is not unipotent. 
\end{proof}

Using Lemma \ref{finord} (see \cite[Lemma 2.4]{MiSa}) and \Cref{BM} (see \cite[Theorem 4.5]{BoMo}), in particular Corollary \ref{cor-BM}, 
and the structure of the automorphism group of a connected semisimple Lie group, we prove the following.

\begin{thm} \label{Non-solv} Any connected non-solvable Lie group has topological $R_\infty$-property. 
In particular, this holds for any connected semisimple Lie group. 
\end{thm}

\begin{proof}
Let $G$ be connected Lie group. Suppose $G$ is non-solvable. Then the radical $R$ of $G$ is a proper characteristic subgroup and $G/R$ is semisimple. 
By Lemma \ref{endo} it is enough to assume that $G$ is semisimple. Let $Z$ be the center of $G$, then $\Ad (G)\cong G/Z$ is a 
connected linear Lie group with trivial center.  Again by Lemma \ref{endo} it is enough to assume that $G$ is a 
connected semisimple Lie group with trivial center, i.e.\ $G$ is a closed subgroup of $\GL(d,\R)$ for some $d\in\N$, $d\geq 2$. 

Let $\varphi \in \Aut(G)$ and $\du\varphi$ be the corresponding Lie algebra automorphism of $\G$, the Lie algebra of $G$. 
If $\varphi \in \Inn(G)$, then by Lemma \ref{inner} and Theorem 4.1 of \cite{PrSh}, we have that $R(\varphi)= \infty$. Now suppose $\varphi\not\in\Inn(G)$. 
As $G$ is semisimple, $\Aut(G)$ has finitely many connected components and $\Aut(G)^0=\Inn(G)$, and thus $|\Aut(G)/\Inn(G)|$ is finite. 
As $\Aut(G)$ is a Lie group, it follows from Theorem 3.7 of Ch.\ XV in \cite{H} that $\Aut(G)=F\,\Inn(G)=\Inn(G)\,F$, where $F$ is a finite group. 
Therefore, $\varphi=i_g\circ\varphi_1$, where $i_g$ is an inner automorphism by $g\in G$ and $\varphi_1\in F$ is a finite order 
automorphism of $G$. Now by Lemma \ref{inner} we may replace $\varphi$ by $\varphi_1$ and assume that the order of $\varphi$ is finite.
Then the order of $\du\varphi$ is also finite, i.e.\ $\du\varphi$ is a semisimple automorphism of $\G$. Now by Corollary \ref{cor-BM}, 
there exists a one-parameter subgroup $\{x_t=\exp(tX)\mid t\in\R\}$ in $G$ which is not unipotent and $\{x_t\mid t\in\R\} \subset \Fix(\varphi$).

Suppose the order of $\varphi$ is $m$. If possible, suppose that $R(\varphi)= p < \infty$.
Then there exist $y_1, \ldots, y_p \in G$ such that $G = \bigcup_{j=1}^p [y_j]_\varphi$. 
Then $[x_t]_\varphi\in \{[y_j]_\varphi\mid 1\leq\ j\leq p\}$, $t\in\R$.  Let $a_n=x_{\frac{1}{n!}}$, $n\in\N$. 
For some fixed $y_j$, $[a_n]_\varphi =[y_j]_\varphi$ for infinitely many $n=n_k\in\N$. 
Passing to a subsequence if necessary, we may assume that $n_k\to\infty$ and that 
$a_{n_k}\to e$ as $k\to\infty$.
 
Now by Lemma \ref{finord} (see \cite[Lemma 2.4]{MiSa}), for the sequence $\{a_{n_k}\}$, we have that 
\begin{align}
[a_{n_k}^m]_\Id =[a_{n_1}^m]_\Id \implies 
a_{n_k}^m = g_k\, a_{n_1}^m \, g_k^{-1}
&\ \mbox{ for some }\  g_k \in G,
 \  k\in\N. 
\label{eq(1)}
\end{align}
Since $G$ is semisimple $[G,G]=G$ and as $G$ is linear, we get that $G\subset\SL(d,\R)$, where $d\in \N\mi\{1\}$ as above, 
i.e.\ $\det g=1$ for all $g\in G$. Hence the product of all the eigenvalues of every $g\in G$ is equal to $1$.
Suppose $\lambda_1,\ldots, \lambda_d$ are the eigenvalues of $a_{n_1}^m$. \Cref{eq(1)} implies that eigenvalues 
of each $a_{n_k}^m$ are the same as those of $a_{n_1}^m$. For $l_k={\frac{n_k!}{n_1!}}$, $a_{n_k}^m$ is an $l_k$th root of 
$a_{n_1}^m$, it follows that $\{\lambda_1,\ldots, \lambda_d\}=\{\lambda_1^{l_k},\ldots, \lambda_d^{l_k}\}$, $k\in\N$. 
 As $l_k\to \infty$, we get that $|\lambda_i|=1$, and also that each $\lambda_i$ is a roots of unity. 
 Then there exists $l\in\N$ such that all the eigenvalues of $a_{n_1}^{ml}$ are equal to $1$. Hence all the eigenvalues of each 
 $a_{n_k}^{ml}$ are also equal to $1$. Thus the set $S=\{a_{n_k}^{ml}\mid k\in\N\}$ consist of unipotent elements. Moreover, 
 as $a_{n_k}\to e$, we have that $S$ generates a dense subgroup in $\{x_t\mid t\in\R\}$, and hence each $x_t$ is unipotent 
 (as $G$ is semisimple with trivial center, this is equivalent to the fact that each $\Ad x_t$ is unipotent). This leads to a 
 contradiction. Therefore, our assumption that $R(\varphi)$ is finite is wrong, and we have that $R(\varphi)=\infty$.
Thus $G$ has topological $R_\infty$-property.
\end{proof}

\Cref{Non-solv} enables us to construct some more  examples of Lie groups with topological $R_\infty$-property as follows: 

\begin{example}
One can take any connected semisimple, or more generally, non-solvable Lie group $L$ and take any compactly generated 
solvable subgroup $H$ of $\Aut(L)$.  As $H^0\ltimes L$ is non-solvable, it has topological $R_\infty$-property by \Cref{Non-solv}. 
Now by \Cref{inf-solv}, $H\ltimes L$ has topological $R_\infty$-property. Moreover, if we take any compactly 
generated solvable Lie group $M$, then by \Cref{inf-solv}, $M\times L$ has topological $R_\infty$-property.
\end{example}

As we know that the universal covering group $\tilde G$ of a connected Lie group $G$ is also a connected Lie group. 
Any automorphism $\alpha$ of $G$ lifts uniquely to an automorphism $\tilde\alpha$ of $\tilde G$. Moreover, 
if $\eta:\tilde G\to G$ is the covering map, then $\ker\eta$ is a discrete central subgroup of $G$ and 
$\{\beta\in\Aut(G)\mid\beta(\ker\eta)=\ker\eta\}=\{\tilde\alpha\mid\alpha\in\Aut(G)\}$. Moreover, $\G$ is the 
Lie algebra of both $G$ and $\tilde G$ and $\du\alpha=\du\tilde\alpha$. 
Hence the following corollary can be easily deduced.

\begin{cor} \label{covering}
Let $G$ be a connected Lie group and $\tilde G$ be the universal covering group of $G$. Let $\ap\in\Aut(G)$ 
and $\tilde\ap\in\Aut(\tilde G)$ be the lift of $\ap$. Then $R(\ap)=\infty$  if and only if $R(\tilde\ap)=\infty$. If $\tilde G$ 
has topological $R_\infty$-property, then so does $G$. 
\end{cor}

\begin{proof} Let $G$ and $\alpha$ be as in the hypothesis. 

\smallskip
\noindent{\bf Step 1:} Suppose $G$ is solvable. Then $\tilde G$ is also solvable.
Suppose $R(\alpha)=\infty$. Let $\eta:\tilde G\to G$ be the covering map. Note that $G$ is isomorphic to $\tilde G/\ker\eta$, 
$\tilde\alpha$ keeps $\ker\eta$ invariant, and $\alpha$ is the quotient automorphism on $G$ induced by $\tilde\alpha$. 
 Therefore, by Lemma \ref{endo}, $R(\tilde\alpha)\geq R(\alpha)=\infty$. 

Now suppose $R(\tilde\alpha)=\infty$. Then by Theorem 3.1 of \cite{PrSh} we have that $1$ is an eigenvalue of $\du\tilde\alpha$.
Since $\du\alpha=\du\tilde{\alpha}$, then $1$ is also an eigenvalue of $\du\alpha$. Again by Theorem 3.1 of \cite{PrSh} we have that 
$R(\alpha)=\infty$. Now the second assertion easily follows from the first in case $G$ is solvable. 

\smallskip
\noindent{\bf Step 2:} If $G$ is non-solvable, then $\tilde{G}$ is a connected non-solvable Lie group, and the assertions hold 
trivially in this case by \Cref{Non-solv}.
\end{proof}

\begin{remark} \label{covering2} Note that if the universal covering group $\tilde G$ of a connected Lie group $G$ has topological 
$R_\infty$-property, then all the covering group of $G$ has this property, moreover, for a discrete central subgroup of $\tilde G$ 
(resp.\ $G$), $\tilde G/D$ (resp.\ $G/D)$ has this property, as $\tilde G$ is the the universal covering group of all the covering group 
of all these groups. That is, if any simply connected Lie group $G$ has topological $R_\infty$-property, then so does 
$G/D$, where $D$ is any discrete central subgroup of $G$. For the group $G$ of $n\times n$ upper triangular real matrices, $n\geq 2$, 
since $G^0$ is simply connected and both $G$ and $G^0$ have topological $R_\infty$-property \cite[Theorem 5.3]{PrSh}, we get that 
$G^0/D$ (resp.\ $G/D$) has this property where $D$ is any discrete central subgroup contained in $G^0$ (resp.\ in $G$).  
(This is also possible to show directly using \cite[Theorem 5.1]{PrSh}.) 

Conversely, if a connected Lie group $G$ has topological 
$R_\infty$-property then its universal covering group $\tilde G$ need not have this property, since there can be 
more automorphisms of $\tilde G$ than the automorphisms which are lift of automorphisms of $G$. If $G$ is non-solvable, then 
so is $\tilde G$ and hence it has topological $R_\infty$-property by \Cref{Non-solv}. The question arises if the converse of \Cref{covering} holds  
for connected solvable Lie groups. The answer is negative as shown below.\end{remark}

The following examples show that the universal covering group of the Walnut group does not have topological $R_\infty$-property, even 
though the Walnut group has this property. In fact, we show that certain nontrivial covering group of the Walnut group does not have topological 
$R_\infty$-property while certain other nontrivial covering group has this property. 

\begin{example} \label{non-ex} The Walnut group is defined as $W=\SO(2,\R)\ltimes \Hm/D$, where $\Hm$ is the 3-dimensional 
Heisenberg group and $D\cong\Z$ is a non-trivial discrete central subgroup of the center $Z\cong\R$ of $\Hm$. We recall the details 
about the action of $\GL(2,\R)$ on $\Hm$ for the sake of completeness. If we denote a generic element $(y_{ij})$ in $\Hm$ by the tuple 
$(a,b,c)$, where $a=y_{12}$, $b=y_{23}$ and $c=y_{13}$, for $\psi=(x_{ij})\in \GL(2,\R)$ and $(a,b,c)\in\Hm$, let 
 $$
 \psi(a,b,c)= (x_{11}a+x_{12}b, x_{21}a+x_{22}b, c\det\psi-\frac{1}{2}ab\det\psi+\frac{1}{2}(x_{11}a+x_{12}b)(x_{21}a+x_{22}b)).$$
 This defines a continuous group action of $\GL(2,\R)$ on $\Hm$ by automorphisms and it keeps the center $Z$ of $\Hm$ invariant, and 
 $\Aut(\Hm)\cong\GL(2,\R)$, as $\Hm/Z\cong\R^2$.  Since $\Hm$ is simply connected and the action of $\Aut(\Hm)$ on $Z\cong\R$ is 
 given as follows: $\psi(0,0,c)\mapsto(\det\psi)(0,0,c)$. We get that $\SL^{\pm}(2,\R)$-action keeps $D$ invariant and 
 $\Aut(\Hm/D)=\SL^{\pm}(2,\R)$, the subgroup of all elements in $\GL(2,\R)$ which have determinant $\pm 1$ 
 (this is because $\Hm$ is  simply connected and $\Aut(\Hm/D)$ is the same as $\{\psi\in\Aut(\Hm)\mid \psi(D)=D\}$, 
 viewed as  Lie algebra automorphisms \cite{DSh}). 
 
Now let $G:=\SO(2,\R)\ltimes\Hm$. Then $G/D = W$, and $G$ is a covering group of $W$.  
We can define an automorphism $\varphi\in\Aut(G)$ such that $\varphi(t)=t^{-1}$ for all $t\in\SO(2,\R)$ and 
$\varphi|_\Hm\in ({\mathfrak D}\mi\{\pm \Id\}){\mathfrak H}$, for the center $\D=\{\alpha\Id\mid \alpha\in\R^*\}$ of $\GL(2,\R)$ and 
${\mathfrak H}=\{\varrho, \xi\}$, where 
$$
\varrho=\begin{bmatrix} 
1 & 0\cr
0& -1\cr
\end{bmatrix} \ \mbox{ and } \ \xi=\begin{bmatrix} 
0 & 1\cr
1& 0\cr
\end{bmatrix}.$$
E.g.\ we can take $\varphi|_\Hm$ as $2\varrho$ or $2\xi$ (see \cite{PrSh}). Since none of the $\varphi$ chosen above has nontrivial 
fixed points, we get that $R(\varphi)=1$ \cite[Theorem 3.1]{PrSh}. 
Thus $G$ does not have topological $R_\infty$-property. By \Cref{covering},  the universal covering group $\tilde G$ of $G$, 
which is the same as the universal covering group $\tilde W$ of $W$, does not have this property. Note that $\tilde G=\tilde W=\R\ltimes \Hm$ 
whose center is isomorphic to $\Z\times\R$ and one can directly show this by taking $\varphi\in\Aut(G)$ as above with $\varphi|_\R=-\Id$ 
and $\varphi|_\Hm$ as above and get that $R(\varphi)=1$. 

There is another covering group $H$ of $W$ given by $H:=\R\ltimes (\Hm/D)$, where the action of $\R$ on $N:=\Hm/D$ is given by the map 
$t\mapsto e^{2\pi it}$ from $\R\to \SO(2,\R)\subset\Aut(N)$. Here, $N$ is the nilradical of $H$ and $Z\cong\Z\times K$ is the center of $H$, where 
$K\cong\mS^1$ is the center of $N$. Note that $\Aut(N)\cong\SL^{\pm}(2,\R)$ as noted above, and it acts on $K$ as $t\mapsto t^{\pm 1}$, $t\in K$. 
For $\varphi\in\Aut(G)$, if $\bar\varphi$ is the automorphism of $H/N\cong\R$ corresponding to $\varphi$, then $\bar\varphi$ keeps $ZN/N\cong\Z$ 
invariant. Hence we get that $\bar\varphi=\pm\Id$; this follows also from the facts that $\Aut(\R)\cong\R^*$ and that all the eigenvalues of  
$\bar\varphi$ are roots of unity \cite[Lemma 3.2 or Remark 3.3]{CSh}.
Arguing as in \cite[Proposition 5.7]{PrSh}, one can show that $H$ has topological $R_\infty$-property. 
\end{example}

\section{Twisted conjugacy classes in almost connected locally compact groups}

In this section, we first discuss twisted conjugacy classes for the shift map on countable product of a fixed group. Then we 
discuss conjugacy classes and twisted conjugacy classes of automorphisms of almost connected locally compact groups 
and obtain some results. We also show that some of the results on Lie groups do not extend to this class of groups. 
We construct some examples of locally compact non-solvable (almost) connected groups which do not have 
(topological) $R_\infty$-property. 

Recall that a locally compact (Hausdorff) group $G$ is said to be almost connected if $G/G^0$ is compact, where $G^0$ is the 
connected component of the identity $e$ in $G$. All compact groups, all Lie groups with finitely many 
connected components and all connected locally compact groups are almost connected. 

\subsection{Twisted conjugacy classes of shift maps}
We prove the following  for shift maps on a group which is a countable product of a fixed group. Here, 
we consider the left shift map (as the right shift map is the inverse of the left shift map and the number of twisted conjugacy classes 
for both the maps are equal). 

\begin{prop} \label{shift}
Let $H$ be an arbitrary nontrivial group. Let $G=\prod_{n\in\Z}H_n$, where $H_n=H$ for all $n\in\Z$. Then for the shift map $\sigma$, 
$R(\sigma^k)=1$ for all $k\in\Z$. In particular, $G$ does not have $R_\infty$-property.
\end{prop}

\begin{proof}
Let $\sigma : G\to G$ be the left shift map defined as follows: For $x_n\in H$, $n\in\Z$, 
$$x= (x_n)_{n\in\Z}=(\ldots,x_{-1},x_0,x_1,\ldots)\in G,  \quad \sigma( x) = (x_{n+1})_{n\in\Z};$$ 
i.e.\ if $\sigma(x)=y=(y_n)_{n\in\Z}$, then $y_n=x_{n+1}$, $n\in\Z$. 
Here $\sigma\in\Aut(G)$.  Note that $e = (e_n)_{n\in\Z}=(\ldots,e,e,e,\ldots)$ is the identity element of $G$, where $e_n=e$ is the 
identity element of $H$, $n\in\Z$ (for convenience, we denote by $e$ for the identity element of $G$ and $H$ both). 
Note that the $\sigma$-twisted conjugacy class of the identity $e$ in $G$ is 
$[e]_\sigma = \{g\sigma(g^{-1})\mid g\in G\}$. Let $g = (g_n)_{n\in\Z}= (\ldots ,g_{-1} ,g_0 ,g_1, \ldots) \in G$.
Then 
$$g\sigma(g^{-1}) =(g_ng_{n+1}^{-1})_{n\in\Z}= (\ldots, g_{-1}{g_0}^{-1}, g_0 {g_1}^{-1},g_1 {g_2}^{-1},\ldots).$$
Let $ x =(x_n)_{n\in\Z}$ be any element in $G$. We show that $x\in [e]_\sigma$. 
We can choose $g=(g_n)_{n\in\Z}=(\ldots, g_{-1}, g_0, g_1, \ldots)\in G$
such that $ x = g\sigma(g^{-1})$, i.e.\ $x_n=g_ng_{n+1}^{-1}$ and $g_{n+1}=x_n^{-1}g_n$, $n\in\Z$. We choose $g_n$, $n\in\Z$,  
by induction as follows. Let us choose 
$g_0=e$, $g_{-1} = x_{-1}$ and $g_1 = x_0^{-1}$. Then $x_0=g_0g_1^{-1}$ and $x_{-1}=g_{-1}g_0^{-1}$. Now suppose for 
some $k\in\N$, $g_i$ is defined for all $-k\leq i\leq k$ such that $x_i=g_ig_{i+1}^{-1}$, for all $-k\leq i< k$. Now let $g_{k+1}=x_k^{-1}g_k$ and 
$g_{-k-1}=x_{-k-1}g_{-k}$. Then $x_i=g_ig_{i+1}^{-1}$ for $-(k+1)\leq i<k+1$. Thus by induction, we can define 
$g_n$, $n\in\Z$, such that for $g=(g_n)_{n\in\Z}$, $x=g\sigma(g^{-1})\in [e]_\sigma$. 
As this holds for any $x\in G$, we have that $G=[e]_\sigma$ and $R(\sigma)=1$. 

Now we want to show that $R(\sigma^k)=1$ for all $k\in \Z$.  As $R(\sigma^k)=R(\sigma^{-k})$, $k\in\N$, 
it is enough to assume that $k\in\N$. We have already shown this for $k=1$. Now suppose $k\geq 2$. Let $x=(x_n)_{n\in\Z}\in G$. We want to show that 
 $x\in [e]_{\sigma^k}$, $k\in\Z$, i.e.\ there exists $g=(g_n)_{n\in\Z}\in G$ such that $x=g\sigma^k(g^{-1})$, i.e.\ $x_n=g_ng_{n+k}^{-1}$, $n\in\Z$. 
 One can find such a $g$ as follows: Set $g_0=\cdots = g_{k-1}=e$. Now for $i=1,\ldots, k-1$, $g_{-i}=x_{-i}g_{k-i}$, and 
 $g_k=x_0^{-1}$ and $g_{-k}=x_{-k}$.  Thus we have $g_n$ for $-k\leq n\leq k$. Now by using the relation $x_n=g_ng_{n+k}^{-1}$, or 
 equivalently, $g_{n+k}=x_n^{-1}g_n$, $n\in\Z$, one can define $g_n$, $n\in\Z$, successively so that $x_n=g_ng_{n+k}^{-1}$, $n\in\Z$.
 Hence $x\in [e]_{\sigma^k}$ for any $x\in G$, and we have that  $[e]_{\sigma^k}=G$, and $R(\sigma^k)=1$, for any $k\in\Z$. 
In particular, $G$ does not have $R_\infty$-property.
\end{proof}

Note that for the shift map $\sigma$ as above, $\Fix(\sigma)=\{g=(g_n)\mid g_n=g_0 \mbox{ for all }n\in\Z\}$ is the group of fixed points of $\sigma$. 
Thus $|\Fix(\sigma)|=|H|$, and hence it is infinite if $H$ is infinite. However, by \Cref{shift}, $R(\sigma)=1$. Note that any 
nontrivial connected (locally) compact group is infinite. Note also that if $G=\prod_{n\in\Z} H_n$ is endowed with the product topology, 
then the shift map $\sigma$ is continuous and it belongs to $\Aut(G)$.  Thus we have the following corollary. 

\begin{cor} \label{cpt-cor}
Let $G=\prod_{n\in\Z}H_n$, where $H_n=H$ for all $n\in\Z$ for some infinite compact group $H$.
Let $\sigma$ be the shift map on $G$. Then $G$ is an infinite compact group, $|\Fix(\sigma)| = \infty$ and  
$R(\sigma^k)=1$, for all $k\in\Z$. In particular, $G$ does not have topological $R_\infty$-property. 
\end{cor}

\begin{remark} \label{cpt-rem} (1) If $H$ is compact and solvable then so is $G$ in \Cref{cpt-cor}, and the corollary illustrates that 
Theorem 3.1$((1)\Leftrightarrow(3))$ of \cite{PrSh} does not extend to infinite 
(connected, locally) compact groups, which are not Lie groups. 

\noindent(2) If $H$ is compact connected and non-solvable, then so is $G$ in \Cref{cpt-cor}, and the corollary illustrates that \Cref{Non-solv} 
does not extend to compact connected non-solvable groups which are not Lie groups. 
\end{remark}

\subsection{Conjugacy classes and twisted conjugacy classes in almost connected locally compact groups}
Any infinite solvable group has infinitely many conjugacy classes; see \Cref{inf-solv}\,(1). However it is not known for a general 
non-solvable group even if it is compact, except when it is a connected Lie group.  
The following theorem extends the first part of Theorem 4.1 of \cite{PrSh} to a certain subclass of almost connected locally compact 
groups. In particular it proves that nontrivial connected locally compact groups and almost connected locally compact non-compact groups have 
infinitely many conjugacy classes. Moreover, the second part of Theorem 4.1 of \cite{PrSh} showed that  for any automorphism $\alpha$ 
of any connected non-nilpotent Lie group, $R(\alpha^n)=\infty$ for some $n\in\N$. However, this does not hold for compact (non-Lie) groups 
as  $R(\sigma^n)=1$ for all $n\in\N$ for the shift map $\sigma$, see \Cref{shift}, see also Remark \ref{cpt-rem}. 
The following theorem also extends the second part of Theorem 4.1 of \cite{PrSh} to any almost connected locally compact group $G$ 
which is not a compact extension of a closed connected nilpotent normal subgroup (i.e.\ $G/N$ is not compact, where $N$ is the 
nilradical of $G^0$). 

\begin{thm} \label{Conjloc} Let $G$ be an almost connected locally compact group. Then the following hold:
\begin{enumerate} 
\item If $G^0$ is nontrivial, then $G$ has infinitely many conjugacy classes. 
\item If $G$ is not a compact extension of a closed connected nilpotent normal subgroup,  then there exists 
a subgroup $L$ of finite index in $\Aut(G)$ such that $R(\alpha)=\infty$ for every $\alpha\in L$; in particular, 
there exists  $n \in \N$ such that $R(\varphi^n) = \infty$ for every $\varphi\in\Aut(G)$. 
\end{enumerate}
\end{thm}

\begin{proof}
Let $G$ be an almost connected locally compact group such that $G^0$ is nontrivial. Then there exists 
$\{K_\alpha\}_{\alpha\in \Lambda}$, a collection of compact normal subgroups in $G$ such that $G/{K_\alpha}$ 
is a Lie group for each $\alpha$ and $\bigcap_{\alpha\in\Lambda} K_\alpha=\{e\}$  \cite[Theorem 5']{Ya}.

\smallskip
\noindent{(1):} Here each $G/ K_\alpha$ is a Lie group with finitely many connected components.  As $G^0$ is nontrivial, 
we can choose $K_\alpha$ small enough so that $(G/K_\alpha)^0$ is nontrivial. By Lemma \ref{endo} it is enough to show that 
$G/K_\alpha$ has infinitely many conjugacy classes; this holds by Theorem 4.1 of \cite{PrSh} and Lemma \ref{inv}\,(1) 
(see \cite[Lemma 2.3\,(1)]{PrSh}). Thus (1) holds. 

\smallskip
\noindent{(2):} Now suppose $G$ is not a compact extension of a closed connected nilpotent normal subgroup. Note that 
$G/G^0$ is compact. Then $G^0$ is not nilpotent. First suppose $G$ is a Lie group. Then $G$ has finitely many 
connected components, i.e.\ $G/G^0$ is finite, for any $\alpha\in\Aut(G)$, $R(\alpha)=\infty$ if 
$R(\alpha|_{G^0})=\infty$ (cf.\ Lemma \ref{inv}\,(1)). As $G^0$ is not nilpotent, by Theorem 4.1 of \cite{PrSh}, the 
first assertion holds for $G^0$, and hence it holds for $G$. Now suppose $G$ is not a Lie group.

Let $N$ be the niradical of $G^0$. Let $K$ be the largest compact normal subgroup of $G$. Then $K$ is 
characteristic in $G$ and $G/K$ is a Lie group with finitely many connected components.
Moreover $(G/K)^0=G^0K/K$ is not nilpotent, otherwise, we would have that $G^0K/K=NK/K$, and hence that 
$G^0\subset NK$, and $G^0/N$ would be compact, which would lead to a contradiction.  As $K$ is characteristic 
in $G$, by Lemma \ref{endo}, it is enough to prove the assertion for $G/K$. As $G/K$ is a Lie group with finitely 
many components and it is not nilpotent, the first assertion follows from the above. 
The second assertion easily follows from the first. 
\end{proof}

\begin{remark} \label{solv-rem} 
Using results from \cite{MSh2} about Cartan subgroups of connected locally compact solvable groups, one can easily show 
that Theorem 5.1 of \cite{PrSh} extends to connected locally compact solvable groups. 
\end{remark}

We have seen that any connected non-solvable Lie group has topological $R_\infty$-property in \Cref{Non-solv}. Now 
the question arises whether any almost connected locally compact non-solvable group has topological $R_\infty$-property. 
The answer is negative in general for certain compact semisimple (non-Lie) groups (see Corollary \ref{cpt-cor} and 
Remark \ref{cpt-rem}). It is also negative in case of some groups which are compact extension of solvable groups.
A connected locally compact group is said to be semisimple if its radical is trivial.

\begin{example}
Let $M=G\times B$, where $G$ is a compact connected semisimple group as in Corollary \ref{cpt-cor} (see also Remark \ref{cpt-rem}), i.e.\ 
$G$ is an infinite countable product of compact semisimple groups 
and $B=\R\ltimes\R^2$ is as in Example 5.6 of \cite{PrSh}. Here $M$ is a connected locally compact non-solvable group with the radical $B$ 
and $M/B$ is compact. In particular, $M$ amenable. Let $\varphi\in\Aut(M)$ be defined as $\varphi(x,y)=(\sigma(x),\phi(y))$, where $\sigma\in\Aut(G)$ 
is the shift map on $G$ and $\phi$ is as in Example 5.6 of \cite{PrSh} (where $\phi$ does not have any nontrivial fixed points). 
As $R(\sigma)=1$ and $R(\phi)=1$, by Lemma \ref{inv}\,(3) (see \cite[Lemma 2.3\,(3)]{PrSh}) we 
have that $R(\varphi)=1$. So $M$ does not have (topological) $R_\infty$-property.
\end{example}

 Now we prove the following which shows that \Cref{Non-solv} 
extends to almost connected locally compact groups $G$ which are non-amenable (i.e.\ $G$ is not a compact extension of a closed 
normal solvable subgroup; equivalently, $G/R$ is non-compact, where $R$ is the radical of $G^0$).

\begin{thm} \label{non-ame}
Any almost connected locally compact non-amenable group has topological $R_\infty$-property.
\end{thm}

\begin{proof}
Let $G$ be an almost connected locally compact group which is non-amenable. Let $K$ be the largest compact normal subgroup of 
$G$. Then $K$ is characteristic in $G$. Also, $G/K$ is a Lie group with finitely many connected components. As $G$ is non-amenable, 
so is $G/K$. By \Cref{endo}, we may replace $G$ by $G/K$, and assume that $G$ is a Lie group with finitely many connected components. 
Moreover, as $G/G^0$ is finite,  $G^0$ is non-amenable. Moreover, as $G^0$ is characteristic in $G$, by \Cref{inv}\,(1), see also \Cref{inf-solv}, 
we may replace $G$ by $G^0$ and assume that $G$ is a connected Lie group. As $G$ is non-amenable, it is not solvable. 
Now by \Cref{Non-solv}, $G$ has topological $R_\infty$-property.
\end{proof}

\medskip
\noindent{\bf Acknowledgements:} 
The authors would like to thank Sushil Bhunia for valuable discussions during the 40th Annual Conference of the Ramanujan Mathematical Society at IIIT Delhi (2025), 
in which he pointed out a certain useful result of Mitra and Sankaran on twisted conjugacy classes of finite order automorphisms. Riddhi Shah would like 
to acknowledge the ARG-MATRICS grant from ANRF, India (ANRF/ARGM/2025/000695/MTR).

\end{document}